\documentclass[11pt]{amsart}
\usepackage{amsmath,amssymb,amsthm}
\usepackage[margin=1in]{geometry}
\usepackage{mathrsfs}
\usepackage[hidelinks]{hyperref}

\numberwithin{equation}{section}

\theoremstyle{plain}
\newtheorem{theorem}{Theorem}[section]
\newtheorem{proposition}[theorem]{Proposition}
\newtheorem{lemma}[theorem]{Lemma}
\newtheorem{corollary}[theorem]{Corollary}
\theoremstyle{definition}

\theoremstyle{remark}

\newcommand{\C}{\mathbb{C}}
\newcommand{\Q}{\mathbb{Q}}
\newcommand{\Z}{\mathbb{Z}}
\newcommand{\cO}{\mathcal{O}}
\newcommand{\cE}{\mathcal{E}}
\newcommand{\bV}{\mathbb{V}}
\DeclareMathOperator{\rk}{rk}
\DeclareMathOperator{\tr}{tr}
\DeclareMathOperator{\ord}{ord}
\DeclareMathOperator{\Supp}{Supp}
\DeclareMathOperator{\End}{End}

\DeclareMathOperator{\Sym}{Sym}

\title[Positivity of Hodge line bundles and Iitaka subadditivity]{Positivity of Hodge line bundles and an analytic proof of Iitaka subadditivity}
\hypersetup{pdftitle={Positivity of Hodge line bundles and an analytic proof of Iitaka subadditivity}}

\author{Jixiang Fu}
\address{Fudan University}
\email{majxfu@fudan.edu.cn}

\author{Yunyang Xiao}
\address{Fudan University}
\email{23110840015@m.fudan.edu.cn}

\begin{document}

\begin{abstract}
We give an analytic proof of the subadditivity of Kodaira dimension for algebraic fiber spaces over $\C$. For a polarized integral pure variation of Hodge structure whose highest nonzero step is a line bundle, we prove that the parabolic extension of this bundle descends along its nef reduction. We establish adjoint bigness on the reduction base by interpolation and a boundary estimate. The resulting comparison of sections reduces the problem to Iitaka subadditivity for fibers of log general type, which we established previously using fixed-point metrics in \cite{LG}. Our proof follows the strategy of OpenAI while establishing the required properties of the highest Hodge line bundle without involving $o$-minimal geometry.
\end{abstract}
\maketitle

\section{Introduction}\label{sec:introduction}

An algebraic fiber space is a surjective morphism with connected fibers between smooth connected complex projective varieties. We prove the following conjecture of Iitaka \cite{Iit72}.

\begin{theorem}\label{thm:subadditivity}
Let $f:X\to Y$ be an algebraic fiber space with general fiber $F$. Then
\[
  \kappa(X)\ge\kappa(F)+\kappa(Y).
\]
\end{theorem}

Koll\'ar \cite{Kollar} proved the inequality when $F$ is of general type. OpenAI proved the conjecture over algebraically closed fields of characteristic zero \cite[Theorem~1.1]{Ope}. We follow the reduction in \cite[\S\S6--7]{Ope}, which uses log subadditivity for an intermediate fibration with fibers of log general type. Kov\'acs and Patakfalvi \cite{KP} gave an algebraic proof of this case using the moduli of stable log varieties. In \cite{LG} we gave an analytic proof for Kawamata log terminal (klt) pairs on smooth varieties using the fixed-point metrics we constructed in \cite{FX}. We shall use a stronger form of this result concerning relative log-pluricanonical systems \cite[Theorem~1.1]{LG}.

Our second ingredient is the following theorem on the highest Hodge line bundle. OpenAI proved the descent and adjoint bigness assertions in \cite[Theorem~8.1]{Ope}. To construct the base of the descent, OpenAI \cite[Lemma~8.5]{Ope} uses the algebraic factorization of the full period map due to Bakker, Brunebarbe, and Tsimerman \cite{BBT}. We obtain the base directly by nef reduction, without using $o$-minimal geometry, and prove adjoint bigness by $L^2$ interpolation and a boundary estimate. We write $n(H)$ for the dimension of the nef reduction of a nef rational line bundle $H$.

\begin{theorem}\label{thm:highest-line}
Let $Z_0$ be a smooth connected complex projective variety and $U_{\rm H}$ the complement of a simple normal crossings divisor. Let $\bV_{\Z}$ be an integral pure variation of Hodge structure on $U_{\rm H}$ with a flat rational polarization. Suppose that $F^{q+1}=0$ and the entire step $F^q$ is a line bundle. Then the rational parabolic extension $H$ of $F^q$ is nef. On a smooth projective modification $\mu:Z\to Z_0$, its nef reduction is represented by a surjective morphism $p:Z\to S$ with connected fibers onto a smooth projective variety. For some nef rational line bundle $P$ on $S$,
\[
  \mu^*H\sim_{\Q}p^*P,\qquad n(H)=\dim S=n(P).
\]
If $S$ is a point, then $H\sim_{\Q}0$. Otherwise $K_S+cP$ is big for every sufficiently large rational $c$.
\end{theorem}

For Theorem~\ref{thm:subadditivity}, put $k=\kappa(F)$ and $\ell=\kappa(Y)$. We may assume $k,\ell\ge0$, since the inequality is otherwise vacuous. On suitable models the relative Iitaka fibration factors $f$ as $X\xrightarrow{g}Z\xrightarrow{h}Y$. The general fiber of $g$ has Kodaira dimension zero, and that of $h$ has dimension $k$.

Over a dense Zariski-open subset of $Z$ we use unitary coefficients to realize the first nonzero pluricanonical direct image of $g$ as a tensor power of a highest Hodge line bundle. Theorem~\ref{thm:highest-line} gives $p:Z\to S$ and $P$ after modification. The growth of the fiber integrals defining the Hodge metric determines an effective boundary $B$ on $Z$ such that
\[
  H^0(X,mK_X)\simeq H^0\bigl(Z,m(K_Z+B+p^*P)\bigr)
\]
for all sufficiently divisible $m$. The divisor $K_Z+B+p^*P$ is big on a general fiber of $h$, which need not itself be of general type.

An ample perturbation of $P$ gives a klt pair on $Z$ with fibers of log general type over $Y$. By \cite[Theorem~1.1]{LG}, we can choose global sections $u_0,\ldots,u_k$ of a multiple of the relative log canonical divisor such that $u_1/u_0,\ldots,u_k/u_0$ are algebraically independent on a general fiber of $h$. Using the bigness of $K_S+cP$ and $L^2$ extension from a fiber of $p$, we cancel the perturbation and combine these ratios with $\ell$ independent ratios from $Y$.

In the proof of Theorem~\ref{thm:highest-line}, numerical triviality of $H$ on a general fiber of the nef reduction forces the highest Hodge line bundle to be flat along that fiber wherever the variation is defined. This allows a subvariation of a tensor power to descend over a Zariski-open subset of $S$. The level sets of its full Hodge filtration have analytic closure in $S$. A positive-dimensional level set through a very general point would therefore give a curve of $P$-degree zero through that point, contradicting $n(P)=\dim S$.

Thus the full filtration has generic differential rank $n=\dim S$. Suppose $n>0$ and let $r$ be the generic rank of the curvature of $P$, with $1\le r\le n$. Write $D_{\rm mon}$ for the reduced boundary with nontrivial monodromy. For a fixed auxiliary divisor $Q$ and sufficiently large divisible $m$, $L^2$ interpolation gives
\[
  h^0\bigl(S,Q+m(K_S+D_{\rm mon}+cP)\bigr)\ge C m^n c^r.
\]
Subtracting $mD_{\rm mon}$ costs only $O(m^n c^{r-1})$ sections (cf.~\cite[Lemma~8.8]{Ope}). For fixed large $c$, removing $Q$ costs $O(m^{n-1})$ more, proving the bigness of $K_S+cP$.

The argument in Section~\ref{sec:subadditivity} also applies to positive rational twists by $K_Y$. For a rational divisor $D$ on a smooth projective variety $V$, let $\mathcal K_V(D)\subseteq\C(V)$ be the field generated over $\C$ by $u/v$ with $u,v\in H^0(V,mD)$ and $v\ne0$, as $m$ ranges over the positive integers for which $mD$ is integral. Put $K_{X/Y}=K_X-f^*K_Y$ and $D_\delta=K_{X/Y}+\delta f^*K_Y$.

\begin{corollary}\label{cor:positive-twists}
Assume $k,\ell\ge0$ and fix a rational number $\delta>0$. Then
\[
  f^*\mathcal K_Y(K_Y)\subseteq\mathcal K_X(D_\delta)=\mathcal K_X(K_X).
\]
There is an integer $N_\delta>0$ such that for every positive multiple $N$ of $N_\delta$ the rational map defined by $|ND_\delta|$ has image of dimension $k$ on a general fiber of $f$.
\end{corollary}

\textbf{Disclosure of AI Use.} We used AI tools to facilitate our understanding of the original proof in \cite{Ope} and to assist with certain computations. While the use of the highest Hodge line bundle is inspired by \cite{Ope}, the idea of combining nef reduction with a boundary estimate to establish the required adjoint bigness without involving $o$-minimal geometry is our own. The analytic approach to the remaining steps of the proof was developed independently by the authors. We take full responsibility for the mathematical content of this paper.

\section{Curvature estimates and extensions of Hodge vector bundles}\label{sec:curvature}

We write line bundles additively and use $\sim_{\Q}$ for rational linear equivalence. Hermitian products are linear in the first variable. A frame of weight $\phi$ has squared norm $e^{-\phi}$ and first Chern form $dd^c\phi$, where $dd^c=(i/2\pi)\partial\bar\partial$. We omit $i/2\pi$ in curvature matrices. For a top form $v$ of degree $l$ we write $|v|^2=i^{l^2}v\wedge\bar v$.

Let $\pi:M\to N$ be a surjection of smooth connected complex projective varieties with $q_0=\dim N>0$. Fix finitely many distinct regular values $s_i$ and a line bundle $E$ on $M$ with a plurisubharmonic (psh) weight $\phi$. Suppose a function $\lambda$ on $N$, smooth off the $s_i$, satisfies
\[
  \lambda=q_0\log|z|^2+O(1)\ \text{at each }s_i,\qquad
  dd^c\Psi\ge\pi^*\omega,\qquad \Psi=\phi+\pi^*\lambda,
\]
in centered coordinates and in the sense of currents, for a K\"ahler form $\omega$ on $N$.

\begin{lemma}\label{lem:lift}
Let $v_i$ be holomorphic sections of $K_M+E$ on neighborhoods of $\pi^{-1}(s_i)$, square integrable there for $\phi$. There is a section of $K_M+E$ on $M$ whose restriction to each $\pi^{-1}(s_i)$ agrees with $v_i$.
\end{lemma}
\begin{proof}
By properness each $v_i$ is defined over a ball about $s_i$. Choose disjoint such balls and smooth cutoffs $\chi_i$ equal to one near $s_i$. Put $v=\sum_i\pi^*\chi_i\,v_i$. Remove a smooth very ample divisor $B$ and use a positive metric to obtain a strictly psh exhaustion $\rho=-\log\|s_B\|^2\ge0$ on $M'=M\setminus B$. For $\omega_\epsilon=\pi^*\omega+\epsilon dd^c\rho$ and $\epsilon>0$,
\[
  i\partial\bar\partial(\Psi+\epsilon\rho)\ge2\pi\omega_\epsilon,\qquad
  |(\pi^*\eta)(\xi)|\le|\eta|_\omega\,|d\pi(\xi)|_\omega\le|\eta|_\omega\,|\xi|_{\omega_\epsilon}.
\]
The covector bound holds even at critical points. Since the volume factor cancels for top forms, we apply the estimate for line bundles with singular metrics \cite[Corollary~(5.3)]{Demailly2012} on $M'$ to solve $\bar\partial u_\epsilon=\bar\partial v$ with
\[
  \int_{M'}|u_\epsilon|^2 e^{-\Psi-\epsilon\rho}
  \le C\sum_i\int_{\pi^{-1}(\Supp d\chi_i)}
  |v_i|^2e^{-\Psi}\pi^*|\bar\partial\chi_i|_\omega^2<\infty,
\]
uniformly, as $\lambda$ is bounded on the cutoff annuli and $e^{-\epsilon\rho}\le1$.

On $\{\rho<j\}$ we can replace the weight by $\Psi$ at the cost of a factor $e^{\epsilon j}$. Let $u$ be a diagonal weak limit on these sublevel sets as $\epsilon\downarrow0$. Since $e^{-\Psi}$ is locally bounded below, $\bar\partial u=\bar\partial v$ in the sense of distributions. Lower semicontinuity and exhaustion imply $\int_{M'}|u|^2e^{-\Psi}<\infty$.

Thus $v-u$ extends holomorphically across $B$ by local $L^2$ removability. Recovering $u$ by subtraction, we find it holomorphic near the fibers. A nonzero value there would force its weighted integral in a submersion box to dominate a positive multiple of $\int_0^\delta r^{2q_0-1-2q_0}\,dr=\infty$. Thus $v-u$ takes the prescribed values.
\end{proof}

For one pole, translate a fixed cutoff of $q_0\log|z|^2$ in smaller balls of a finite atlas. Its Hessian is bounded below by $-C\omega$ independently of the point and the neighborhood of definition of the section. A fixed sufficiently positive twist from $N$ therefore suffices.

We work on $U_{\rm H}$ as in Theorem~\ref{thm:highest-line} with a polarized integral pure variation $\bV_{\Z}$ of weight $w$. The curvature and extension arguments apply to arbitrary Hodge numbers unless we assume that the highest nonzero step has rank one. The Hodge metric $h$ identifies the flat holomorphic vector bundle $\mathcal V$ smoothly with the direct sum $\cE=\bigoplus_j E^j$ of the Hodge vector bundles $E^j=F^j/F^{j+1}$. For the polarization $Q$, put $Q_0=i^{-w}Q(\cdot,\overline{\cdot})$. Since $h$ equals $(-1)^j Q_0$ on $E^j$, preservation of $Q_0$ makes the adjacent blocks allowed by transversality adjoints. With $D_h$ the graded Chern connection and $\theta$ the degree-lowering part,
\[
  \nabla=D_h+\theta+\theta^*,\qquad
  \bar\partial_{\mathcal V}=D_h''+\theta^*,\qquad \bar\partial_{\cE}=D_h''.
\]
Write $J_{\rm gr}|_{E^j}=jI$, $A_\xi=\theta(\xi)$ and $g_\theta(\xi,\bar\xi)=\|A_\xi\|^2$ in Hilbert--Schmidt norm. When the highest nonzero step $T=F^q$ is a line bundle, put $\beta(\xi)v=\nabla_\xi v\bmod T$ for a local section $v$ of $T$. In a flat frame $\beta$ is the differential of the holomorphic map to projective space defined by the fibers of $T$. We take the ranks of $\theta$ and $\beta$ as linear maps on the tangent space.

\begin{lemma}\label{lem:disk}
The curvature of $\det F^j$ is the Gram form of $\theta|_{E^j}$. In particular, the curvature of the highest Hodge line bundle $T$ is the Gram form of $\beta$. For $C=1+\|J_{\rm gr}\|^2$ one has
\begin{equation}\label{eq:disk}
  (\log\det g_\theta)_{\xi\bar\xi}\ge C^{-1}\|A_\xi\|^2,\qquad
  \|\theta(\partial_t)\|^2\le\frac{2C}{|t|^2y^2},\quad y=-\log|t|^2,
\end{equation}
the first where $\theta$ is injective on tangent vectors, the second on a punctured unit disk.
\end{lemma}
\begin{proof}
Separating types and degrees in $\nabla^2=0$ gives, with $A=A_\xi$ and $A_j=A|_{E^j}$,
\[
  D_h''\theta=0,\quad [A_\xi,A_\zeta]=0,\quad
  \Theta^{\cE}_{\xi\bar\xi}=-[A,A^*],\quad
  \tr\Theta^{E^j}_{\xi\bar\xi}=\|A_j\|^2-\|A_{j+1}\|^2.
\]
The isometric determinant decomposition of $F^j$ telescopes the sum of traces to $\|A_j\|^2$, and $Av$ represents $\beta(\xi)v$ orthogonally for $v\in T$.

For an orthonormal basis $V_j$ of the holomorphic image bundle $W_\theta\subset\End\cE$, the subbundle formula with second fundamental form $\mathrm{II}$ reads
\[
  (\log\det g_\theta)_{\xi\bar\xi}=-\tr\Theta^{W_\theta}_{\xi\bar\xi}
  =\|\mathrm{II}_\xi\|^2+\sum_j\bigl(\|[A^*,V_j]\|^2-\|[A,V_j]\|^2\bigr).
\]
The negative terms vanish by commutativity. For $A\ne0$ take $V_1=A/\|A\|$. Then
\[
  \tr(J_{\rm gr}[A,A^*])=\tr([J_{\rm gr},A]A^*)=-\|A\|^2,\qquad
  \|[A^*,V_1]\|^2\ge\|A\|^2/C
\]
by Cauchy--Schwarz.

On a disk apply this inequality to the pullback wherever $b=\|\theta(\partial_t)\|^2>0$. On a relatively compact disk of radius $R$, the function $b_R=2CR^2/(R^2-|t|^2)^2$ satisfies $(\log b_R)_{t\bar t}=b_R/C$. A maximum of $b/b_R$ above one would be interior with $(\log(b/b_R))_{t\bar t}>0$. Let $R$ increase to one. In the upper half-plane coordinate $\zeta$ the bound becomes $C/(2(\operatorname{Im}\zeta)^2)$. Pulling back by the covering map $t=e^{i\zeta}$ proves the punctured disk estimate in \eqref{eq:disk}. On smaller polydisks, slicing and the Gram inequality thus bound $g_\theta$ by a constant times the product metric, Poincar\'e in punctured variables and Euclidean in the others.
\end{proof}

\begin{lemma}\label{lem:flat}
On a punctured coordinate disk put $f_v=\|v\|^2$ for a nonzero flat section $v$ along a ray. Let $t_0$ lie on this ray at a fixed outer radius and let $M_t$ denote monodromy around the circle based at $t$. Uniformly in the other coordinates, for $y\ge2$,
\begin{equation}\label{eq:transport}
  \|M_t^{\pm1}\|_{h_t}\le e^{C'/y},\qquad
  |\log f_v(t)-\log f_v(t_0)|\le C'(1+\log y).
\end{equation}
Integral monodromy is quasi-unipotent around each boundary component. On a smooth connected quasi-projective base a vector flat up to sign satisfies $D_hv=\theta v=\theta^*v=0$. For a global flat endomorphism $B$ on such a base, both $B^*$ and $[J_{\rm gr},B]$ are flat.
\end{lemma}
\begin{proof}
On any disk let $A=\theta(\partial_t)$. Since $D_{h,t}v=-Av$, $D_{h,\bar t}v=-A^*v$ and $D_{h,\bar t}A=0$,
\[
  (f_v)_t=-2\langle Av,v\rangle,\qquad
  (f_v)_{t\bar t}=2\langle AA^*v,v\rangle+2\|Av\|^2=2(\|A^*v\|^2+\|Av\|^2).
\]
Applying Cauchy--Schwarz to both $\langle Av,v\rangle$ and $\langle v,A^*v\rangle$ and adding the bounds, we obtain $|(f_v)_t|^2\le f_v(f_v)_{t\bar t}$. Thus $\log f_v$ is psh. Integrating $|d\log f_v|\le4\|A\|\,|dt|$ with \eqref{eq:disk} around circles and along rays proves \eqref{eq:transport}. Conjugacy forces all meridian eigenvalues to have modulus one. The characteristic polynomials of their matrix powers have bounded integral coefficients, so each eigenvalue has only finitely many powers.

For $v$ flat up to sign, $\log f_v$ is single valued and grows as $O(1+\sum_i\log y_i)$ near a simple normal crossings compactification, by successive radial estimates. In one variable add $\delta\log(|t_i|/R)$, apply the maximum principle up to radius $R$ and let $\delta\downarrow0$. Repetition bounds $\log f_v$ by its outer torus maximum. Its psh extension is constant by compactness, so the second derivative and flatness prove the assertion for $v$.

For a flat endomorphism $B$ the same argument on $\End\cE$ gives $D_hB=[\theta,B]=[\theta^*,B]=0$. These identities persist under adjoints and commutation with $J_{\rm gr}$ since $D_hJ_{\rm gr}=0$ and $[J_{\rm gr},\theta]=-\theta$.
\end{proof}

\begin{proposition}\label{prop:parabolic-extension}
On local root charts with unipotent meridians the Hodge filtration extends by subbundles of the logarithmic flat vector bundle. With trivial meridians the variation extends smoothly. If the highest step is a line bundle $T$, a sufficiently divisible power $T^d$ extends to a nef line bundle $L$ with psh weights and squared frame norms satisfying
\begin{equation}\label{eq:frame-bounds}
  0<c_*\le h_L\le C\Bigl(\prod_i y_i\Bigr)^\gamma,\qquad y_i=-\log|t_i|^2\ge2
\end{equation}
in boundary coordinates. The rational parabolic extension $H=L/d$ commutes with pullback by morphisms of smooth pairs taking interior to interior.
\end{proposition}
\begin{proof}
For the extension of the filtration see \cite{Schmid,Deng}. We derive the extension and the metric bounds together from \eqref{eq:transport} (cf.~\cite[Lemma~9.1]{Ope}). Take a common root order $d$ killing the semisimple parts by Lemma~\ref{lem:flat}. Upstairs write $(t_i,u)$ for the coordinates and $M_i$ for the unipotent meridians. From a flat row frame $e\mapsto eM_i$ form
\[
  e_{\log}=e\exp\Bigl(-\sum_i\frac{\log t_i}{2\pi i}\log M_i\Bigr),\qquad Y_*=\prod_i y_i.
\]
Since the nilpotents commute, the connection has logarithmic poles and the exponential and its inverse are polynomials in the logarithms. On bounded sectors we deduce from \eqref{eq:transport}, starting on an outer torus, that $C^{-1}Y_*^{-a}|v|\le\|v\|_h\le CY_*^a|v|$ in this frame and likewise in exterior powers.

For the metric $h_j$ on $\det F^j$, Lemma~\ref{lem:disk} bounds its Chern form by $0\le\alpha_j\le C\Omega$, where $\Omega=dd^c\rho$ and $\rho=|u|^2-\sum_i\log y_i$. Extend $\alpha_j$ by zero. To check closedness, use $\chi_R=\prod_i\chi((\log y_i)/R)$ with $\chi$ smooth, one up to $1$ and zero from $2$ on. The metric $\Omega$ dominates a smooth metric and has finite volume. Since $|d\chi_R|_\Omega=O(R^{-1})$, the Stokes error against compactly supported tests tends to zero. The psh extension of $\rho$ has curvature dominating the zero extension of $\Omega$. Thus for a local potential $\psi$ of the extended $\alpha_j$, both $\psi$ and $C\rho-\psi$ have psh representatives. Their upper bounds imply $C\rho-O(1)\le\psi\le O(1)$ on a smaller box.

A parallel unit frame $s$ for the flat metric $e^\psi h_j$ on the universal cover has multipliers $e^{2\pi i\lambda_i}$, $0\le\lambda_i<1$. In logarithmic exterior coordinates $a_j=s\prod_i t_i^{-\lambda_i}$ is single valued with
\[
  C^{-1}Y_*^{-A}\prod_i|t_i|^{-\lambda_i}\le |a_j|
  \le CY_*^A\prod_i|t_i|^{-\lambda_i}.
\]
A Laurent coefficient of index $-k<0$ in $t_i$ is $O(r^{k-\lambda_i}|\log r|^A)$ on circles of radius $r$ with other coordinates fixed. Thus $a_j$ extends in all variables. Boundedness and the lower estimate force $\lambda_i=0$. If $a_j$ vanished on a stratum, it would decay at least linearly on a disk transverse to all components through that point, contradicting the same lower bound. The closed Pl\"ucker and incidence relations now extend the flag by subbundles, and $\|a_j\|^2=e^{-\psi}$ proves \eqref{eq:frame-bounds} upstairs.

For trivial meridians the barrier argument for a flat basis and its dual bounds $h$ and $h^{-1}$. In extended frames $|\det(Q_0|_{F^j})|=\det(h|_{F^j})$ stays bounded below, so the signatures persist. By orthogonality and dimension $(F^j)^{\perp_{Q_0}}=\overline{F^{w-j+1}}$ at the boundary as well. This proves opposedness and preserves the polarization signs on successive orthogonal differences. Transversality extends in flat frames.

A downstairs turn of monodromy $M$ changes the logarithmic frame by $M\exp(-\log(M^d)/d)$. The extended flag is invariant by uniqueness. Even at crossings the stabilizers have exponent dividing $d$ and act trivially on fibers of $T^d$. Averaging a frame over the stabilizer and translating along the orbit descends this power with \eqref{eq:frame-bounds}. The weights extend by local upper boundedness.

A holomorphic isometry between two such powers off a proper analytic subset extends uniquely. At a general point of each missing prime both its coefficient and reciprocal grow at most as powers of the logarithm. Laurent expansion and then Hartogs extension suffice. This glues the local line bundles, identifies common powers and proves pullback compatibility, since a pulled-back boundary equation at such a point is a unit times a power of the parameter.

The line bundle $L$ is algebraic by GAGA. All positive powers of its squared frame norms are locally integrable by \eqref{eq:frame-bounds}. In positive dimension Lemma~\ref{lem:lift} for the identity with one pole makes $K_{Z_0}+A+lL$ globally generated for every integer $l>0$ with $A$ fixed sufficiently ample. Dividing degrees on curves by $l$ and letting $l\to\infty$ proves nefness.
\end{proof}

\section{The nef reduction of the highest Hodge line bundle}\label{sec:descent}

Put $T_0=F^q$ in Theorem~\ref{thm:highest-line}. Fix a reference fiber $V$ of $\bV_{\Q}=\bV_{\Z}\otimes\Q$ with monodromy group $\Gamma$. For $x$ on the universal cover of $U_{\rm H}$, let $\ell_x\subset V_{\C}$ be the line obtained by transporting a fiber of $T_0$ back along the path specified by $x$. We prove a version of the tensor replacement in \cite[Lemma~8.4]{Ope}.

\begin{lemma}\label{lem:effective}
For some integer $e>0$ there is a polarized integral subvariation $\mathbb H\subset\bV_{\Z}^{\otimes e}$ whose entire highest step is $T_0^{\otimes e}$ with its tensor metric. For every element $\gamma$ of the monodromy group of $\mathbb H$,
\begin{equation}\label{eq:eff}
  \gamma\ell_x^{\otimes e}=\ell_x^{\otimes e}\ \text{on a nonempty analytic open subset}
  \quad\Longrightarrow\quad \gamma=1 .
\end{equation}
\end{lemma}
\begin{proof}
Let $K\subset\Gamma$ preserve every $\ell_x$ as a line. It is normal since $\Gamma$ permutes the lines. Each $k\in K$ acts on them by a constant scalar, by continuity and finiteness of its spectrum. Hence $N=[\Gamma,K]$ fixes them pointwise, and $E=V^N$ is a rational subsystem containing them after complexification.

A generator of the determinant of the intersection lattice of $E$ is flat up to sign. By Lemma~\ref{lem:flat} on exterior powers it is $D_h$-parallel and killed by $\theta,\theta^*$. The kernel of exterior multiplication by this vector is $E_{\C}$. All three operators therefore preserve $E_{\C}$ and, by adjunction, its orthogonal complement. In particular the orthogonal projection $\Pi$ is flat.

By Lemma~\ref{lem:flat}, $[J_{\rm gr},\Pi]$ is flat as well. At every fiber this commutator commutes with the transported $N$, so preserves its invariants. On $E_{\C}$ it equals $(1-\Pi)J_{\rm gr}$ with image in $E_{\C}^\perp$, and thus vanishes. Consequently $E$ is graded and the polarization restricts to it.

For $k\in K$ the operator $B=k|_E$ commutes with $\Gamma|_E$ by the definition of $N$. It extends to a flat endomorphism of $E$. For $A=[J_{\rm gr},B]$, Lemma~\ref{lem:flat} makes $A^*$ flat, so it commutes with the monodromy element $B$ and
\[
  \|A\|^2=\tr([J_{\rm gr},B]A^*)=\tr(J_{\rm gr}[B,A^*])=0.
\]
Thus $K|_E$ preserves the grading, polarization and lattice, hence lies in a finite group of integral isometries for a positive definite metric.

Choose $e$ divisible by the exponent of $K|_E$. Equip $(\Sym^e E)^K\subset E^{\otimes e}$ with the intersection lattice and restricted tensor polarization. Normality and preservation of the grading make this a subvariation $\mathbb H$. By the choice of $e$, its highest Hodge line bundle is $T_0^{\otimes e}$ with the original tensor metric. A lift to $\Gamma$ of an element as in \eqref{eq:eff} preserves the original lines on that analytic open subset by injectivity of the Veronese map, hence everywhere by holomorphic continuation. It belongs to $K$ and acts trivially on $\mathbb H$.
\end{proof}

Apply \cite[Theorem~2.1]{Bauer} to a nef integral multiple of $H$ from Proposition~\ref{prop:parabolic-extension}. The almost holomorphic nef reduction has connected compact general fibers on which $H$ is numerically trivial. Every noncontracted curve through a very general point has positive $H$-degree. For descent via the algebraic period image, see \cite[Lemma~8.5]{Ope}.

Resolve the base, then take a log resolution of the graph together with the inverse image of $Z_0\setminus U_{\rm H}$. Stein factorization gives connected fibers for $p:Z\to S$. Over a dense Zariski-open subset $S^\circ$ of $S$ the fibers map by $\mu:Z\to Z_0$ into compact fibers of the nef reduction, so $\mu^*H$ is numerically trivial on them. Shrink for smoothness of $p$ and all dominant boundary strata, removing the images of the others. This gives a relative simple normal crossings boundary. Resolving off this family, first downstairs and then upstairs, we may assume $\Sigma=S\setminus S^\circ$ and $Z\setminus W_{\rm H}$ have simple normal crossings, where $W_{\rm H}=\mu^{-1}(U_{\rm H})\cap p^{-1}(S^\circ)$.

\begin{lemma}\label{lem:descent}
On $W_{\rm H}$ the variation $\mu^*\mathbb H$ is the pullback of a polarized integral variation $\mathbb H_S$ on $S^\circ$. Write $T_S$ for its highest Hodge line bundle. A monodromy element preserving each transported fiber of $T_S$ on a nonempty analytic open subset of the universal cover is the identity. For sufficiently divisible $d$, let $L$ extend $T_S^{\otimes d}$ as in Proposition~\ref{prop:parabolic-extension}. There is an isometry
\begin{equation}\label{eq:powered-isometry}
  (\mu^*T_0)^{\otimes a_0}\simeq p^*L\quad\text{on }W_{\rm H},\qquad a_0=ed.
\end{equation}
The nef rational line bundle $P=L/a_0$ satisfies $\mu^*H\sim_{\Q}p^*P$ and $n(P)=\dim S=n(H)$.
\end{lemma}
\begin{proof}
For $s\in S^\circ$ put $G=p^{-1}(s)$, $G^\circ=G\cap W_{\rm H}$. Local lifts of real coordinate fields tangent to the boundary patch by a partition of unity. Their flows on the proper family trivialize the pair differentiably. Since $G^\circ$ is connected, we have an exact sequence
\[
  \pi_1(G^\circ)\longrightarrow\pi_1(W_{\rm H})\longrightarrow\pi_1(S^\circ)\longrightarrow1 .
\]
The psh weights of $e\mu^*H$ restrict to $G$ since they are finite on $G^\circ$. In positive fiber dimension the resulting positive curvature current has zero mass against a complementary power of an ample form by numerical triviality. Thus $\theta$ annihilates the highest Hodge line bundle in vertical directions by Lemma~\ref{lem:disk}, and $\theta^*$ kills it by degree. Together with $D_h$-invariance, this proves flatness on $G^\circ$, which is automatic for point fibers.

Fix an element of the kernel of $\pi_1(W_{\rm H})\to\pi_1(S^\circ)$. Change base point along any path in $W_{\rm H}$ ending on any $G^\circ$. By exactness at the new base point the element comes from a loop in $G^\circ$, so it preserves the line transported back along the path. Over the isomorphism locus of $\mu$, the lifts obtained in this way fill a nonempty analytic open subset of the universal cover of $U_{\rm H}$. By \eqref{eq:eff} the kernel acts trivially. Hence the integral system and polarization descend.

On every $G^\circ$ a full flat basis is now single valued. Lemma~\ref{lem:flat} on this smooth quasi-projective fiber annihilates both vertical off-diagonal blocks, so the filtration is constant in flat frames. Local holomorphic sections of $p$ descend the filtration with its transversality and metric. To verify \eqref{eq:eff} for $\mathbb H_S$, lift a loop by surjectivity. The inverse image of the analytic open subset on which the transported lines are fixed contains a small analytic open subset over the isomorphism locus of $\mu$.

Take $d$ also divisible by the original extension order for $T_0$. The descended tensor metric induces \eqref{eq:powered-isometry}, which extends to an isomorphism of line bundles $a_0\mu^*H\simeq p^*L$ by Proposition~\ref{prop:parabolic-extension}. If $S$ is a point, the projection formula implies $H\sim_{\Q}0$.

For very general $s$ in the common Zariski-open subset of the base models, choose $x\in G$ where $\mu$ is an isomorphism and $\mu(x)$ satisfies the curve test above. By constructibility, each of the countably many dense Zariski-open subsets of $Z$ defining these conditions meets such a fiber densely, so Baire's theorem applies. For any integral curve $B$ through $s$, pull back to its normalization and cut by very ample hyperplanes through a lift of $x$ transversely to the fiber. The resulting curve through $x$ dominating $B$ projects to a curve $C\subset Z$ with $\mu(C)$ noncontracted. Thus $\deg(C/B)P\cdot B=\mu^*H\cdot C>0$, proving the dimension assertion.
\end{proof}

Let $D_{\rm mon}$ be the reduced union of components of $\Sigma$ with nonidentity monodromy of $\mathbb H_S$, including those of finite order. By Proposition~\ref{prop:parabolic-extension} the variation extends to $S^*=S\setminus D_{\rm mon}$ with $T_S^{\otimes d}=L|_{S^*}$. Condition \eqref{eq:eff} persists for $T_S$ since loops in $S^*$ can be moved off the filled components.

\begin{lemma}\label{lem:ranks}
If $n=\dim S>0$, the full filtration of $\mathbb H_S$ has generic differential rank $\max_{S^*}\rk\theta=n$. For the highest Hodge line bundle $T_S$ we have $1\le r:=\max_{S^*}\rk\beta\le n$.
\end{lemma}
\begin{proof}
In flat graph coordinates the differential of $F^j$ is $\nabla F^j\bmod F^j$. By transversality it factors through $E^j$ into $E^{j-1}$ as the corresponding block of $\theta$. Thus the joint differential of the flag has rank $\rk\theta$.

Fix $x\in S^*$ and let $Z_x$ consist of $z\in S^*$ reached by some transport $A:x\to z$ with $AF^j_x=F^j_z$ for all $j$. Such $A$ is a Hodge isometry since it is real and preserves the polarization. On a relatively compact flat chart uniform metric comparison leaves only finitely many integral matrices. Each realized transport continues throughout the chart. Its matching locus is defined by the vanishing of the holomorphic composites
\[
  F^j_x\xrightarrow{A}\mathcal V_z\longrightarrow\mathcal V_z/F^j_z\qquad\text{for all }j.
\]
Hence $Z_x$ is closed analytic there.

Suppose $z_\nu\in Z_x$ approaches a boundary point with an infinite-order meridian $M_{i,\nu}$. Conjugating by matching transports $A_\nu$ produces integral matrices $A_\nu^{-1}M_{i,\nu}A_\nu$ at $x$ whose norms and inverse norms tend to one by \eqref{eq:transport}. Integrality forces a constant subsequence. Its common value is an isometry and thus has finite order, a contradiction.

If all meridians are finite, simultaneous roots make them trivial. In the smooth extension on this chart the same finiteness argument applies. Each realized matrix continues on the connected punctured chart and its equations extend across the axes. The components not contained in the axes form the upstairs closure. Its finite image is analytic and equals $\overline{Z_x}$ locally.

If the maximal rank were less than $n$, choose $x$ of maximal rank satisfying the curve test for $P$. The constant rank theorem supplies a positive-dimensional local level set through $x$ in $Z_x$. By Chow's theorem and hyperplane sections, $\overline{Z_x}$ contains a complete integral curve through $x$. On its normalization over $S^*$ the filtration is locally constant in flat frames, since it takes only finitely many values in each chart. At the remaining points all meridians are finite, so the smooth root extensions give bounded weights for $L$ even along ramified branches. These harmonic weights extend harmonically. The curve has $P$-degree zero, a contradiction.

Finally, if $r=0$, the transported fibers of $T_S$ would all coincide. By \eqref{eq:eff} the monodromy would be trivial, and Lemma~\ref{lem:flat} on a global flat basis would force $\theta=0$.
\end{proof}

\section{Boundary estimates and adjoint bigness}\label{sec:boundary}

Assume $n>0$ and keep the notation of Lemmas~\ref{lem:descent} and~\ref{lem:ranks}. On $S^*$ put
\[
  \alpha=c_1(P,h_P)=\frac1e c_1(T_S,h_{T_S}),\qquad H_{\log}=K_S+D_{\rm mon}.
\]
Thus $\alpha$ is the normalized Gram form of $\beta$ divided by $e$. Applying \eqref{eq:disk} and \eqref{eq:frame-bounds} on $S^*$ leaves cusp factors only along $D_{\rm mon}$. Assume $r<n$ in the next two lemmas.

\begin{lemma}\label{lem:tangency}
Near almost every point of a component $D_i=(t=0)$ of $D_{\rm mon}$, the kernel of $\beta$ extends from its maximal rank locus to a subbundle of the ordinary tangent bundle tangent to $D_i$. In coordinates $(t,u)$ the tangential coefficients of $\alpha^r$ on the slices of constant $t$ are $O(y^{-2})$, where $y=-\log|t|^2$.
\end{lemma}
\begin{proof}
Work away from the other components. Under $t=w^d$, the ordinary frame vector $\partial_t$ lifts to $(d\,w^d)^{-1}w\partial_w$. By Proposition~\ref{prop:parabolic-extension} the highest Hodge line bundle $T_S$ extends as a subbundle and the connection has logarithmic poles. Thus the matrix of $\beta$ in the downstairs tangent frame and upstairs extended bundle frames is meromorphic in $w$. Choose a nonzero $r$-minor of least order in $w$. Wherever its leading coefficient does not vanish on the axis, Cramer's rule writes the kernel as a holomorphic graph, since all numerator minors have at least this order. In the downstairs frame the graph is unique off the axis, so its coefficients are invariant under deck turns and their Taylor series descend in $w^d$.

If the kernel were transverse, a local holomorphic section $X$ with $Xt=1$ would parametrize a family of transverse disks by its flow from $D_i$. The line bundle $T_S$ is parallel on each punctured disk by holomorphicity and $\beta(X)=0$. In a common flat sector one turn in $t$ on each disk thus represents the same meridian fixing the transported lines on a nonempty analytic open subset. This contradicts \eqref{eq:eff} since the downstairs meridian is nonidentity, even when its $d$th power is trivial. Compare \cite[Lemmas~8.6--8.7 and~9.2]{Ope}.

Write a kernel frame as $Y_a+t b_a\partial_t$ for $1\le a\le n-r$, with $Y_a$ tangent to the slices. Complete the $Y_a$ by $r-1$ bounded fields to a tangential frame. By \eqref{eq:disk},
\[
  \|\beta(Y_a)\|=|t b_a|\,\|\beta(\partial_t)\|=O(y^{-1}).
\]
The remaining images are bounded, so every tangential wedge of $r$ images is $O(y^{-1})$. Taking Gram products proves the estimate.
\end{proof}

\begin{lemma}\label{lem:boundary-intersection}
Every component $D_i$ of $D_{\rm mon}$ and every ample class $[\omega]$ satisfy $D_i\cdot P^r\cdot[\omega]^{n-1-r}=0$.
\end{lemma}
\begin{proof}
We use the cutoff and concentration argument of \cite[Lemmas~9.1--9.2]{Ope}. Take a Hermitian metric $\Omega$ comparable to the product cusp metrics on $S^*$. It has finite volume and $0\le\alpha\le C\Omega$. Write $\alpha=\alpha_0+dd^c\psi$ relative to a smooth metric on $P$. By \eqref{eq:frame-bounds}, $\psi\in L^1(\Omega^n)$ since $\int_2^\infty(\log y)y^{-2}\,dy<\infty$. For every smooth closed $(n-r,n-r)$-form $\zeta$ on $S$ we claim
\begin{equation}\label{eq:pairing}
  \int_{S^*}\alpha^r\wedge\zeta=\int_S\alpha_0^r\wedge\zeta .
\end{equation}
Use the cutoffs $\chi_R$ of Proposition~\ref{prop:parabolic-extension} with $y_i=-\log\|s_i\|^2\ge2$ for defining sections of the $D_i$ in smooth metrics. The first and mixed second derivatives of $\log y_i$ are bounded in the cusp metric, so $|dd^c\chi_R|_\Omega\le C/R$. With $B_r=\sum_{a=0}^{r-1}\alpha^a\wedge\alpha_0^{r-1-a}$ closed, integration by parts gives
\[
  \left|\int_{S^*}\chi_R(\alpha^r-\alpha_0^r)\wedge\zeta\right|
  =\left|\int_{S^*}\psi\,dd^c\chi_R\wedge B_r\wedge\zeta\right|
  \le\frac{C_\zeta}{R}\int_{S^*}|\psi|\Omega^n.
\]
Dominated convergence proves \eqref{eq:pairing}.

Fix a K\"ahler representative $\omega$ and put $\Psi=\alpha^r\wedge\omega^{n-1-r}$. For $x=\|s_i\|^2$ and smooth curvature $\Theta_i$ of $\cO(D_i)$, use the representative
\[
  \Theta_i+dd^c\log(x+\epsilon)
  =\frac{\epsilon}{x+\epsilon}\Theta_i+
  \frac{i}{2\pi}\frac{\epsilon x}{(x+\epsilon)^2}\,
       \partial\log x\wedge\bar\partial\log x
\]
on $S^*$, since $dd^c\log x=-\Theta_i$ there. Apply \eqref{eq:pairing} at fixed $\epsilon>0$, taking $R\to\infty$ first. The intersection equals the integral of $\Psi$ against this representative.

Write $x=|t|^2a(t,u)$ with $a$ smooth and positive. As $\epsilon\downarrow0$, the term involving $\Theta_i$ and the square of $\partial\log a$ both tend to zero after integration by domination by $C\Omega^n$. The square of $dt/t$ selects only tangential coefficients of $\Psi$. Substituting $t=\sqrt\epsilon\,v$ transforms its normal density into
\[
  \frac{a(\sqrt\epsilon\,v,u)}{(1+|v|^2a(\sqrt\epsilon\,v,u))^2}\,\frac{dA(v)}{\pi}.
\]
Let $\Omega_u$ be the tangential product cusp metric. Since $\alpha\le C\Omega$, the rescaled normal term wedged with $\Psi$ and extended by zero is bounded on smaller boxes by $C(1+|v|^2)^{-2}dA(v)\,\Omega_u^{n-1}$. This bound is integrable even at crossings. By Lemma~\ref{lem:tangency} the integrand tends to zero almost everywhere. Dominated convergence and a partition of unity settle the normal term. Cauchy--Schwarz against the positive form $\Psi$ controls the mixed terms by the two squares.
\end{proof}

We return to $1\le r\le n$. For log canonical bigness under generic immersivity see \cite{BC}. We need a lower bound sensitive to the generic rank of $\beta$. Fix a positive line bundle $A$ such that $K_S+A$ is very ample, a smooth $Q\in|K_S+A|$ and $M_c=H_{\log}+cP$ for rational $c\ge1$.

\begin{lemma}\label{lem:interpolation}
There is a constant $C_0>0$ such that for each rational $c\ge1$ and all sufficiently large $m$ clearing denominators,
\begin{equation}\label{eq:interior-count}
  h^0(S,Q+mM_c)\ge C_0m^nc^r .
\end{equation}
\end{lemma}
\begin{proof}
In a logarithmic volume frame of $H_{\log}$ the metric induced by $g_\theta$ has weight
\[
  \Phi=\log\det g_\theta+\sum_i\log|t_i|^2,\qquad
  \det g_\theta\le C\prod_i(|t_i|^2y_i^2)^{-1}.
\]
The bound follows at all crossings from Hadamard's inequality and \eqref{eq:disk}. The weight is strictly psh where $\theta$ has rank $n$ by \eqref{eq:disk} and extends by local upper boundedness across the rank drop and then the boundary. Write $\Theta$ for its positive curvature current.

By holomorphicity and Lemma~\ref{lem:ranks}, $\theta$ and $\beta$ attain ranks $n$ and $r$ on a common ball. In a flat frame the highest Hodge line bundle $T_S$ is locally generated by $(1,f_1,\ldots,f_{N-1})$, $N=\rk\mathbb H_S$. Since the differentials $df_i$ represent $\beta$, we can use $r$ independent components as coordinates $z'$ and complete them by $z''$. Uniform comparison of smooth norms on a smaller box gives, for some fixed $a>0$,
\[
  \Theta+c\alpha\ge a\bigl(c|dz'|^2+|dz''|^2\bigr).
\]
For a radius $R$ to be fixed, use disjoint ellipsoids in the box with centers $x$ on a rectangular grid and equations
\[
  b_x(z)=\frac{m}{R^2}\bigl(c|z'-x'|^2+|z''-x''|^2\bigr)<1 .
\]
Spacings $3R/\sqrt{mc}$ and $3R/\sqrt m$ on both real and imaginary axes in the respective groups allow at least $C_R(mc)^r m^{n-r}$ centers in a smaller fixed box for large $m$.

Take $\chi_{\rm int}$ smooth, supported in $[0,1)$ on the nonnegative axis and one near zero. The function $\lambda=n\sum_x\chi_{\rm int}(b_x)\log b_x$, continued by zero, is psh near each center with pole $n\log|z-x|^2+O_{m,c}(1)$. Rescaling the cutoff annuli to a fixed annulus gives
\[
  dd^c\lambda\ge-\frac{Cm}{R^2}\bigl(c|dz'|^2+|dz''|^2\bigr),
\]
with $C$ independent of the number of centers by disjointness. Fix $R$ with $C/R^2<a$. The weight of $A+mM_c$ is smooth at the centers and after addition of $\lambda$ its curvature still dominates that of $A$ globally. Lemma~\ref{lem:lift} for the identity prescribes arbitrary values there, proving \eqref{eq:interior-count}.
\end{proof}

\begin{lemma}\label{lem:restriction}
For an ample rational line bundle $N$ on a smooth projective $d'$-fold $V$ and all sufficiently large $m$ with $mN$ integral,
\[
  h^0(V,mN)\le C_{d'}m^{d'}\int_V c_1(N)^{d'} .
\]
Only the threshold depends on $(V,N)$.
\end{lemma}
\begin{proof}
For $d'=0$ count points. Otherwise take a smooth positive metric with curvature $\omega_N$. At $x$ remove the real part of a holomorphic polynomial of degree at most two from the weight by changing frames. In centered coordinates $\phi_N=z^*H_xz+O(|z|^3)$ with $H_x>0$. For fixed $(V,N)$ and large $m$, compactness ensures $m\phi_N\le2$ and Levi matrix at least $H_x/2$ throughout $z^*H_xz<1/m$, uniformly in $x$. This ellipsoid has Euclidean volume $c_{d'}m^{-d'}/\det H_x$. The submean inequality for the local coefficient therefore gives
\[
  |s(x)|_{mN}^2\le C_{d'}m^{d'}\int_V |s|_{mN}^2\,\omega_N^{d'} .
\]
Take the supremum over the $L^2$ unit ball. Since evaluation takes values in a line, its squared norm is the sum of squared values on an orthonormal basis. Integrating against $\omega_N^{d'}$ proves the claim.
\end{proof}

\begin{proof}[Conclusion of the proof of Theorem~\ref{thm:highest-line}]
By Proposition~\ref{prop:parabolic-extension} and Lemma~\ref{lem:descent} it remains to prove bigness when $n>0$. Following the subtraction argument of \cite[Lemma~8.8]{Ope}, remove $D_{\rm mon}$ successively $m$ times from $Q+mM_c$ and then remove $Q$ once. Choose $J$ very ample so that $B=J-H_{\log}-Q$ and $B+D_{\rm mon}$ are globally generated. For $0\le i\le m$ the difference
\[
  m(J+cP)-(Q+mM_c-iD_{\rm mon})
  =(m-i)B+i(B+D_{\rm mon})+(m-1)Q
\]
is generated. The restriction exact sequence bounds each loss by $h^0$ of the current line bundle on the divisor removed. Multiplication by a section of the difference nonzero at all its generic points is injective there by reducedness, as is restriction to the sum over smooth components. Applying Lemma~\ref{lem:restriction} to $J+cP$ on each component and using \eqref{eq:interior-count}, we obtain
\begin{equation}\label{eq:boundary-cost}
  \frac{h^0(S,m(K_S+cP))}{m^n}
  \ge C_0c^r-C_1 D_{\rm mon}\cdot(J+cP)^{n-1}
  -\frac{C_1}{m}Q\cdot(J+cP)^{n-1}.
\end{equation}
Here $C_1$ is independent of $c$, while the threshold for $m$ may depend on $c$.

The boundary polynomial $D_{\rm mon}\cdot(J+cP)^{n-1}$ has degree at most $r-1$. This is immediate for $r=n$, including curves. For $r<n$ its $r$th derivative is a constant multiple of $D_{\rm mon}\cdot P^r\cdot(J+cP)^{n-1-r}$, zero by Lemma~\ref{lem:boundary-intersection} since $J+cP$ is ample. Thus the boundary costs only $O(m^n c^{r-1})$ sections. For each sufficiently large rational $c$, hold $c$ fixed and let $m$ tend to infinity through clearing multiples in \eqref{eq:boundary-cost}. The loss from $Q$ tends to zero, leaving a positive lower bound. Hence $K_S+cP$ is big.
\end{proof}

\section{Hodge realization of pluricanonical forms}\label{sec:realization}

In this section $g:V\to Z$ is a smooth projective family with connected fibers of dimension $n$ over a smooth connected complex algebraic variety. Suppose the geometric generic fiber has Kodaira dimension zero, and let $b$ be its least positive degree with nonzero plurigenus. By generic base change in each degree one may equivalently use a very general fiber. For the role of minimality see \cite[Lemma~6.3]{Ope}. We construct the variation directly with unitary coefficients.

The torsion-free sheaf $g_*\cO_V(bK_{V/Z})$ has rank one since two independent forms would define a nonconstant map on the geometric generic fiber. Fix a rational frame $s$ of the line bundle $A_b=(g_*\cO_V(bK_{V/Z}))^{**}$. After shrinking to a dense Zariski-open subset $U=U_g$ of $Z$, base change holds through degree $b$, $s$ generates the direct image and every fiber satisfies $P_b=1$, $P_j=0$ for $0<j<b$. Set
\[
  I(z)=\int_{V_z}|s_z|^{2/b},\qquad
  |\varphi\eta^b|^{2/b}=|\varphi|^{2/b}i^{n^2}\eta\wedge\bar\eta .
\]

For $b>1$ take a projective log resolution $\pi:V_1\to V|_U$ of the evaluation divisor, including the exceptional locus. Shrinking $U$ for smoothness on all strata and removing vertical components, we have a smooth family $q:V_1\to U$ with
\[
  K=K_{V_1/U},\quad D_{\rm ev}=\operatorname{div}(s)=\sum_i d_iD_i,\quad
  B_{\rm ram}=\sum_{b\nmid d_i}D_i,
\]
where $D_{\rm ev}$ has relative simple normal crossings. Differential pullback adds $bK_{V_1/V}$ to the pulled-back divisor. On each fiber, extension across codimension two preserves plurigenera and change of variables preserves $I$ since the density acquires the squared absolute Jacobian.

In a local frame $\eta$ of $K$, off $D_{\rm ev}$ put
\[
  s=\varphi\eta^b,\qquad \|\eta^{-1}\|^2=|\varphi|^{2/b},\qquad
  \nabla\eta^{-1}=\frac{d\varphi}{b\varphi}\otimes\eta^{-1}.
\]
Under $\eta'=u\eta$ we have $\varphi'=u^{-b}\varphi$, so the squared norm changes by $|u|^{-2}$ and the connection form by $-du/u$. This flat Chern connection uses the absolute differential. Evaluation by $s$ trivializes its $b$th power isometrically and horizontally. A positive meridian has holonomy $\exp(-2\pi i d_i/b)$, and for $d_i=bm_i$ the frame $z_i^{-m_i}\eta^{-1}$ removes the pole along $D_i=(z_i=0)$. Thus the unitary flat line bundle extends to $V_1^\circ=V_1\setminus B_{\rm ram}$.

The holonomy on each fiber $G$ has order $b$, even for $B_{\rm ram}=0$. If its order $l$ properly divided $b$, then $K_G^l$ would have a parallel frame $v$ off $D_{\rm ev}|_G$. After rescaling, $v^{b/l}=s_G$. Thus $v$ is locally bounded and extends across the divisor, contradicting $P_l(G)=0$.

Let the holonomy $\pi_1(V_1^\circ)\to\mu_b$ act by multiplication on $\Z[\zeta_b]$ for a primitive $b$th root of unity $\zeta_b$. Equip the resulting $\mathbb L_{\Z}$ with the positive definite flat form $B_0(x,y)=\operatorname{Tr}_{\Q(\zeta_b)/\Q}(x\bar y)$. In coordinates indexed by the embeddings $\zeta_b\mapsto\zeta_b^a$, $1\le a<b$, $(a,b)=1$, the bilinear form and real structure $\tau$ satisfy
\[
  B_0(x,y)=\sum_a x_a y_{-a},\qquad
  (\tau y)_a=\overline{y_{-a}},\qquad B_0(x,\tau y)=\sum_a x_a\overline{y_a}.
\]
At a point off $D_{\rm ev}$ choose $v$ with $s(v^b)=1$. Parallel transport extends the assignment $e_a\mapsto v^a$ on coordinate idempotents to an isometry of each summand with the $a$th power of the unitary flat line bundle. The algebraic logarithmic extension is
\begin{equation}\label{eq:coefficient-lines}
  E=\bigoplus_a E_a,\qquad E_a=K^{-a}\otimes\cO_{V_1}(\lfloor aD_{\rm ev}/b\rfloor).
\end{equation}
Indeed the factor $z_i^{-\lfloor ad_i/b\rfloor}$ in the tensor frame leaves residue $\theta_{i,a}=\{ad_i/b\}$ and squared norm factor $|z_i|^{2\theta_{i,a}}$. All residues along $B_{\rm ram}$ lie in $(0,1)$ by coprimality. The boundary may be empty.

For $b=1$ take $V_1=V|_U$, $q=g|_{V_1}$, $B_{\rm ram}=0$, $E=\cO$ and constant integral coefficients with pairing $1$. In either case write $j:V_1^\circ=V_1\setminus B_{\rm ram}\hookrightarrow V_1$ and fix a relatively ample line bundle $M$ on $V_1$ with $\lambda_{\rm pol}=c_1(M)$.

On a fiber $G$ of $q$ put $B'=B_{\rm ram}|_G$ and $j_G:G^\circ=G\setminus B'\hookrightarrow G$. Write $C^p=\Omega_G^p(\log B')\otimes E|_G$ for the terms of the logarithmic de Rham complex and $H_c^k=H_c^k(G^\circ,\mathbb L_{\C})$.

\begin{lemma}\label{lem:unitary-purity}
The images $F^rH_c^n$ of $\mathbb H^n(G,C^{\ge r})$ in $H_c^n$ define a pure Hodge structure of weight $n$ on $H_c^n(G^\circ,\mathbb L_{\Q})$, with
\[
  F^n H_c^n=H^0(G,K_G(B')\otimes E|_G),\qquad F^{n+1}H_c^n=0 .
\]
\end{lemma}
\begin{proof}
In a logarithmic eigenframe the differential is $D=d+\sum_i\theta_i\,dz_i/z_i\wedge$ after removing a holomorphic unit. For $\iota_i$ contraction by $z_i\partial_{z_i}$,
\[
  D\iota_i+\iota_i D=z_i\partial_{z_i}+\theta_i
\]
on logarithmic coefficients. At a crossing one such operator suffices. Its inverse divides the $z_i^m$ coefficient by $m+\theta_i$, preserving convergence and commuting with $D$. Thus $C^\bullet$ resolves $(j_G)_!\mathbb L_{\C}$ by the interior Poincar\'e lemma.

The extension by zero of the smooth flat de Rham resolution embeds in the total Dolbeault resolution of $C^\bullet$. Both are fine resolutions of the same sheaf, so this inclusion compares compact representatives with logarithmic ones. Over $\Q$ the map $H_c^k(G^\circ,\mathbb L_{\Q})\to H^k(G^\circ,\mathbb L_{\Q})$ is an isomorphism. Indeed, the boundary torus complex contracts by interior multiplication in one circle direction followed by $(T_i-1)^{-1}$ for its monodromy $T_i$.

Residues of opposite characters sum to one in each boundary coordinate. Thus $B_0$ identifies $E|_G$ with $E^\vee|_G(-B')$, and its factor $\prod z_i$ cancels all poles in paired wedges since each $dz_i/z_i$ occurs at most once. Integration on the smooth resolution induces Serre duality between $H^q(G,C^p)$ and $H^{n-q}(G,C^{n-p})$. On page $l$ of the spectral sequence, for $x,y$ of bidegrees $(p,q),(n-p-l,n-q+l-1)$, Stokes' formula on filtered representatives gives
\[
  \langle d_l x,y\rangle=(-1)^{p+q+1}\langle x,d_l y\rangle .
\]
Only the leading columns contribute. Each image is the annihilator of the opposite kernel, so duality passes to the next page and hence to the associated graded. Thus the compact cup pairing is perfect in complementary degrees, and in degree $n$ the symmetry of columns $p,n-p$ gives
\begin{equation}\label{eq:opposed-dimensions}
  \dim F^r H_c^n+\dim F^{n+1-r}H_c^n=\dim H_c^n .
\end{equation}

Choose a K\"ahler form $\omega_0$ in $\lambda_{\rm pol}|_G$. Equip the line bundles associated with the components of $B'$ with smooth metrics such that $\rho_i=-\log\|s_i\|^2>1$. Put
\[
  \omega=C\omega_0-i\partial\bar\partial\sum_i\log\rho_i,\qquad
  -i\partial\bar\partial\log\rho_i=
  \frac{i\partial\rho_i\wedge\bar\partial\rho_i}{\rho_i^2}
  -\frac{i\partial\bar\partial\rho_i}{\rho_i}.
\]
Since $\rho_i+\log|z_i|^2$ is smooth, for $C\gg1$ this metric is comparable to the complete product cusp metric. For $t=|z|$, a term with multiplicities $\epsilon,\delta\in\{0,1\}$ of $dz/z,d\bar z$ has squared $L^2$ norm in this variable bounded by a constant times
\[
  \int_0^{t_0} t^{2\theta+2\delta-1}\rho^{2\epsilon+2\delta-2}\,dt<\infty .
\]
The product of these bounds proves local $L^2$ integrability of the smooth representatives and their differentials even at crossings.

By completeness, compactly supported smooth forms are dense in the maximal domain of $D$ for the graph norm. The reduced Hodge decomposition reads
\[
  \ker D=\mathcal H^k_{(2)}\oplus\overline{D\mathcal A_c^{k-1}},\qquad
  \mathcal H^k_{(2)}=\ker D\cap\ker D^* ,
\]
where $\mathcal A_c$ denotes compactly supported smooth forms. By the K\"ahler identities in parallel frames, harmonic projection preserves types and the bounded operator $\omega\wedge-$ preserves harmonic forms \cite[Theorem~6.18, Propositions~12.2, 12.4 and Corollary~12.8]{DemH}. Pairing with any closed complementary $L^2$ form kills the exact limits by Stokes and Cauchy--Schwarz. In the smooth logarithmic resolution, cohomologous compact and logarithmic representatives differ by $D$ of an $L^2$ form in this domain. Thus harmonic projection on either representative defines $J_k:H_c^k\to\mathcal H^k_{(2)}$ with
\[
  \langle x,y\rangle=\int_{G^\circ} B_0(J_k x\wedge J_{2n-k}y).
\]
Duality makes each $J_k$ injective. It commutes with conjugation, as seen on compact representatives using the parallel real structure. By the truncated resolution $J_n(F^r)$ has first index at least $r$, while $J_n(\overline{F^{n+1-r}})$ has first index at most $r-1$. Hence \eqref{eq:opposed-dimensions} implies $H_c^n=F^r\oplus\overline{F^{n+1-r}}$.

The last column contributes the stated holomorphic top forms in degree $n$. They are closed and $L^2$, hence harmonic since the star acts by a scalar on type $(n,0)$ and the connection is unitary. They therefore inject into cohomology.
\end{proof}

Write $q^\circ=q|_{V_1^\circ}$ and $\mathbb H^k_{c,R}=R^k q^\circ_!\mathbb L_R$ for $R=\Z,\Q,\C$.

\begin{lemma}\label{lem:unitary-variation}
After shrinking $U$, the primitive kernel
\[
  \bV_{\Q}=\ker\bigl(\lambda_{\rm pol}\cup-:\mathbb H^n_{c,\Q}\longrightarrow\mathbb H^{n+2}_{c,\Q}\bigr)
\]
underlies an integral pure variation of weight $n$ with a flat rational polarization. It contains the entire highest step of Lemma~\ref{lem:unitary-purity}.
\end{lemma}
\begin{proof}
Since $\omega-C\omega_0$ is exact on $G^\circ$, its product with a closed compactly supported representative is a compactly supported coboundary. Wedge by $\omega$ preserves harmonic forms and, being bounded and commuting with $D$ on compactly supported forms, preserves exact limits. Hence
\[
  C J_{n+2}(\lambda_{\rm pol}\cup x)=\omega\wedge J_nx .
\]
Injectivity in degree $n+2$ identifies the kernel with classes having primitive harmonic image. Wedge raises type by $(1,1)$, so the kernel is graded and contains all top forms. For compact representatives put
\[
  Q(x,y)=(-1)^{n(n-1)/2}\int_{G^\circ}B_0(x_c\wedge y_c).
\]
This rational form has symmetry $(-1)^n$ and pairs only complementary types by the harmonic integral. For a primitive middle form $\alpha$ of type $(p,q)$, $*\bar\alpha=(-1)^{n(n-1)/2}i^{p-q}\bar\alpha$. Thus $i^{p-q}Q(x,\bar x)=\|J_nx\|_{L^2}^2$ on this type, proving polarization.

As in Lemma~\ref{lem:descent}, flows of lifts tangent to the boundary trivialize the pair locally. Transport of the total coefficient system makes the $\mathbb H^k_{c,R}$ local systems and preserves $Q$ and $\lambda_{\rm pol}$. A finite triangulation adapted to the boundary computes compact supports by finite cellular cochains. Consequently $\mathbb H^n_{c,\Z}$ modulo torsion is a full lattice in $\mathbb H^n_{c,\Q}$. Its intersection with $\bV_{\Q}$ is the required invariant lattice.

Write $\mathcal C^\bullet=\Omega^\bullet_{V_1/U}(\log B_{\rm ram})\otimes E$. The contraction in Lemma~\ref{lem:unitary-purity} works with holomorphic base parameters. The relative Poincar\'e lemma then yields the analytic comparisons
\[
  j_!\bigl(\mathbb L_{\C}\otimes (q^\circ)^{-1}\cO_U\bigr)
  \xrightarrow{\sim}\mathcal C^\bullet,\qquad
  R^k q_*\mathcal C^\bullet\simeq\mathbb H^k_{c,\C}\otimes\cO_U .
\]
Indeed proper base change for the first sheaf reduces the second comparison on stalks to tensoring the fiber cochains with base germs.

Shrink $U$ to an affine Zariski-open subset and use a finite affine cover of $V_1$ for $\mathcal C^\bullet$ and its column truncations. The resulting bounded \v{C}ech complexes have base-linear differentials and flat terms by smoothness. Their cohomology modules are finite by properness applied to each column. Shrink so they and the kernels, images and cokernels of the truncation maps on cohomology are locally free. Tensoring then computes fiber cohomology with the same images.

Restricting algebraic \v{C}ech cocycles to analytic open subsets over the base and extending scalars maps the analytified cohomology vector bundle to the flat holomorphic vector bundle. On each fiber GAGA identifies the first pages of the column spectral sequences, hence their abutments. This proves the isomorphism. Likewise the analytic images of truncations lie pointwise in the corresponding subbundles, whose local algebraic generators lift to truncated classes.

Filter the absolute logarithmic de Rham complex $\mathcal D^\bullet=\Omega_{V_1}^\bullet(\log B_{\rm ram})\otimes E$ by the number of base differentials. The decreasing filtration is given by
\[
  P^j\mathcal D^k=q^*\Omega_U^j\wedge\mathcal D^{k-j}\quad (0\le j\le k),\qquad
  P^j\mathcal D^k=0\quad (j>k).
\]
With base forms first we have
\[
  0\longrightarrow q^{-1}\Omega_U^1\otimes_{q^{-1}\cO_U}\mathcal C^\bullet[-1]
  \longrightarrow\mathcal D^\bullet/P^2\longrightarrow\mathcal C^\bullet\longrightarrow0
\]
with negative relative differential on the left. Multiplication by horizontal sections maps $j_!(\mathbb L_{\C}\otimes(q^\circ)^{-1}[\cO_U\xrightarrow{d}\Omega_U^1])$ to the middle complex, inducing the preceding comparison on both graded pieces. Locally constant scalars in degree zero of the base complex lift flat classes, so their connecting images vanish. By the product rule the connecting map sends $fv$ to $df\otimes v$ for flat $v$, so it is the Betti connection.

Truncation at absolute degree $r$ leaves relative degrees $\ge r$ on the right and $\ge r-1$ on the left, so $\nabla F^r\subseteq\Omega_U^1\otimes F^{r-1}$. On the flat primitive kernel the intersections with $F^r$ and $F^{n+1-r}$ have upper semicontinuous dimensions with constant sum by purity. They are therefore subbundles and inherit transversality.
\end{proof}

\begin{proposition}\label{prop:unitary-realization}
For the family $g$ and generator $s$ in minimal degree $b$, there is a rationally polarized integral pure variation of weight $n$ on a dense Zariski-open subset $U_g\subset Z$ with $F^{n+1}=0$ and $\rk F^n=1$. In the relative de Rham realization the highest Hodge line bundle $T^\circ=F^n$ admits an algebraic frame $\sigma$ and an algebraic isomorphism
\begin{equation}\label{eq:unitary-isometry}
  \iota_s:(T^\circ)^{\otimes b}\xrightarrow{\sim}A_b|_{U_g},\qquad
  \sigma^{\otimes b}\longmapsto s,\qquad
  \|\sigma_z\|^2=I(z)=\int_{V_z}|s_z|^{2/b}.
\end{equation}
It is an isometry for the Hodge tensor metric and the metric $\|s_z\|^2=I(z)^b$.
\end{proposition}
\begin{proof}
Use the variation of Lemma~\ref{lem:unitary-variation}. For $b>1$ put $D=D_{\rm ev}|_G$. By Lemma~\ref{lem:unitary-purity} and \eqref{eq:coefficient-lines}, each embedding contributes the space on the left of
\[
  \begin{aligned}
    H^0(G,K_G(B')\otimes E_a|_G)
    &=H^0\bigl(G,K_G^{1-a}\otimes\cO_G(\lceil aD/b\rceil)\bigr)\\
    &\xrightarrow{\ \cdot s_G\ } H^0(G,(b+1-a)K_G).
  \end{aligned}
\]
Indeed $\lfloor ad_i/b\rfloor+\mathbf 1_{b\nmid d_i}=\lceil ad_i/b\rceil\le d_i$, so multiplication clears every pole and is injective. For $a>1$ the target vanishes since $0<b+1-a<b$. For $a=1$ the identity $\sigma=1$ of $K\otimes K^{-1}$ maps to $s_G$, spanning the target. Thus $\sigma$ generates the entire top direct image $q_*(K(B_{\rm ram})\otimes E)$ algebraically, even when $D\ne0$.

The idempotent $e_1$ has norm one and $(-1)^{n(n-1)/2}i^n=i^{n^2}$. We use the density $|\eta|^2$ both for the Hodge norm of $\sigma=\eta\otimes\eta^{-1}$ and for the rank-one case of our fixed-point equation \cite{FX}. For $x=\|s_z\|^2>0$, we find
\[
  \|\sigma_z\|^2=\int_{G^\circ}|\varphi|^{2/b}|\eta|^2=I(z),\qquad
  x=\int_G|\varphi|^2(|\varphi|^2/x)^{1/b-1}|\eta|^2=x^{1-1/b}I(z).
\]
Thus $x=I(z)^b$, proving the isometry in \eqref{eq:unitary-isometry}.

For $b=1$ the highest Hodge line bundle of ordinary primitive cohomology is $g_*K_{V/Z}$ on $U_g$ and $\sigma=s$. If the fibers are points, then $b=1$, the variation is constant of weight zero and $I(z)=|s_z|^2$.

On changing the frame to $s'=\lambda s$ one has $I'=|\lambda|^{2/b}I$. When $b>1$ the distinguished connection gains $d\lambda/(b\lambda)$. Locally $\gamma^b=\lambda$ identifies the new summands with the old by multiplication by $\gamma^a$, sending $\sigma'$ to $\gamma\sigma$. Two such choices differ by an integral isometry from $\mu_b$. The induced maps on the $b$th power of the highest Hodge line bundle agree, although the integral variation may change.
\end{proof}

\section{The relative Iitaka fibration and fiber integrals}\label{sec:comparison}

Assume $k\ge0$. Let $X_{\rm orig}$ denote the original source and $X$ a smooth projective modification. Write $f$ for both maps to $Y$. Over any Zariski-open subset of $Y$, differential pullback identifies the spaces of $m$-canonical forms with any line bundle twist from $Y$. Indeed, pullback adds $m$ times the effective Jacobian divisor, and the strict transforms of the original primes test regularity downstairs.

For the relative Iitaka reduction see \cite[Proposition~6.4 and Lemma~6.5]{Ope}. We compute the boundary on the intermediate base from the fiber integral in \eqref{eq:unitary-isometry}.

\begin{proposition}\label{prop:ordinary-comparison}
On a suitable model there are algebraic fiber spaces
\[
  X\xrightarrow{g} Z\xrightarrow{h}Y,\qquad p:Z\to S,\qquad hg=f,\qquad \dim Z-\dim Y=k.
\]
There are rational divisors $\Lambda,B$ on $Z$ and a nef rational line bundle $P$ on $S$ such that
\[
  D=K_Z+\Lambda\sim_{\Q}K_Z+B+p^*P.
\]
Here $B$ is effective with simple normal crossings support and coefficients below one. On the geometric generic fiber of $h$, $D$ is big. For every sufficiently large rational $c$, $K_S+cP$ is big. There is an integer $m_0>0$ such that for all positive multiples $m$ of $m_0$ and all $A\in\operatorname{Pic}(Y)$ we have
\begin{equation}\label{eq:ordinary-sections}
  H^0(Z,mD+h^*A)\simeq H^0(X,mK_X+f^*A).
\end{equation}
This isomorphism holds over every Zariski-open subset of $Y$, respects products and takes ratios to their pullbacks by $g$.
\end{proposition}

\subsection{Choice of models}
Put $K=\C(Y)$. Where $f$ is smooth the plurigenera are constant by Siu's theorem \cite[Corollary~0.3]{Siu} applied along chains of disks. Generic base change in each degree and extension of scalars to $\bar K$ show that the geometric generic fiber has Kodaira dimension $k$. Resolve over $K$ a complete pluricanonical system of image dimension $k$ and let $q:V\to T_K$ be the connected part of its Stein factorization. Thus
\[
  aK_V\sim q^*A_T+E,\qquad E\ge0,
\]
where $A_T$ is the finite pullback of a hyperplane and hence ample.

Every ratio of pluricanonical forms of equal degree on $V$ lies in $K(T_K)$. Indeed, a ratio $x/y$ occurs in every multiple of its degree as $xy^{l-1}/y^l$. In a common degree with the defining ratios it must be algebraic over their field by the dimension bound. The assertion follows since $K(T_K)$ is algebraically closed in $K(V)$.

The geometric generic fiber $G$ of $q$ is integral by Stein factorization in characteristic zero and smooth by generic smoothness. We verify $\kappa(G)=0$ for this choice of system, including $k=0$ (cf.~\cite[Theorem~5]{Iitaka} for $k>0$). The restriction of $E$ supplies a nonzero form in degree $a$, since the canonical factor from the base is a constant line.

Two independent forms on $G$ in degree $i$ would force $q_*\cO_V(iK_V)$ to have rank at least two by field extension. Twisting by $lA_T$ for $l\gg1$ makes this sheaf globally generated. Multiply two sections independent at the generic point by the canonical section of $lE$. Their ratio in degree $i+la$ cannot lie in $K(T_K)$, a contradiction.

Let $b$ be the first positive degree with $H^0(G,bK_G)\ne0$. By base change we may choose a generator $u$ over $K(T_K)$ itself. Its powers span in every positive degree divisible by $b$. Spread out the resolved map and the morphism to $X_{\rm orig}$ over $Y$. Choose a smooth Zariski-open subset of the intermediate base over which the family is smooth. On this subset, apply Proposition~\ref{prop:unitary-realization} with $s=u$, including the resolution of the evaluation divisor. This preserves the fiber integral by change of variables.

Compactify this Zariski-open subset over $Y$ to a smooth projective variety with simple normal crossings boundary. Since the entire highest step has rank one, Theorem~\ref{thm:highest-line} applies. Write $Z_0$ for the resulting modification of the compactification and $h_0:Z_0\to Y$, $p_0:Z_0\to S$ for its two maps. If $S$ is a point, take $P=0$, which is ample and big.

Intersect this Zariski-open subset with the isomorphism locus of the modification. Compactify the family over $Z_0$ and take the closure of the graph of its map to $X_{\rm orig}$. Resolve the graph without changing the family over the intersection. Denote the resulting morphism by $g_0:X_0\to Z_0$. The generator defines a rational section $u_0$ of $bK_{X_0/Z_0}$.

We modify the base while keeping $X_0$ fixed. Choose a dense Zariski-open subset of $Z_0$ over which $g_0$ is smooth. A prime meeting its inverse image has center of codimension at most one on $Z_0$. Only finitely many primes $E$ lie outside this inverse image. For any smooth higher base $Z'$ the lift $g':X_0\dashrightarrow Z'$ is regular at their generic points by properness. Let $j_E(Z')$ be the minimum order along $E$ of the coefficients of the differential pullback of a local volume frame in $\Omega^{\dim Z'}_{X_0}$. This order is nonnegative and finite by dominance. For $\gamma:Z''\to Z'$ the chain rule reads
\[
  j_E(Z'')=j_E(Z')-\ord_E((g'')^*\operatorname{Jac}\gamma).
\]
Blow up a center of codimension $c'\ge2$ and resolve without changing the blowup over its smooth part. The subtracted order for that prime is $c'-1$ times the positive order of the center ideal. No other order increases and divisorial centers stay divisorial. Thus the sum over the fixed list decreases until every vertical prime has divisorial center.

Choose a common dense Zariski-open subset $W$ where the models agree, $p_0(W)\subset S^\circ$, both \eqref{eq:powered-isometry} and \eqref{eq:unitary-isometry} hold, and $u$ is regular with $u_z\not\equiv0$ on every fiber. Resolve the complement of $W$ on the last base to simple normal crossings, then resolve the graph of the lift from $X_0$, preserving the family over $W$. Write $\rho:Z\to Z_0$, $\pi_X:X\to X_0$, $\rho g=g_0\pi_X$, $h=h_0\rho$ and $p=p_0\rho$.

Connectedness of the fibers of $f$ makes $K$ algebraically closed in $K(V)$ and hence in $K(T_K)$. By Stein factorization $h$ and $g$ have connected fibers, as does $p$ after modification. Also $\dim Z-\dim Y=\dim T_K=k$. Pulling back the absolute numerator of $u_0$ by differentiation and dividing by the transformed base volume in degree $b$ gives
\begin{equation}\label{eq:model-jacobians}
  \operatorname{div}(u)=\pi_X^*\operatorname{div}(u_0)+bK_{X/X_0}-b\,g^*K_{Z/Z_0}.
\end{equation}

\subsection{Orders of the fiber integral}
Replacing $d,L$ in Lemma~\ref{lem:descent} by $ld,L^{\otimes l}$ for a suitable integer $l>0$, we may assume $b\mid a_0=ed$ without changing $P=L/a_0$. Compose the $(a_0/b)$th tensor power of the inverse of \eqref{eq:unitary-isometry} with \eqref{eq:powered-isometry}. For a local frame $s_L$ of $L$, on $W$ we have
\begin{equation}\label{eq:powered-density}
  \begin{aligned}
    s^{\otimes a_0/b}&\longmapsto \sigma^{\otimes a_0}\longmapsto R=F_s\,p^*s_L,\\
    I(z)&=\int_{X_z}|u_z|^{2/b},\qquad I^{a_0}=|F_s|^2\|p^*s_L\|^2 .
  \end{aligned}
\end{equation}
For a prime $T$ on $Z$, the primes $E$ on $X$ dominating $T$ form a nonempty finite set by proper surjectivity and the decomposition of $g^*T$. Put
\[
  a_E=\ord_E(g^*T),\qquad d_E=b^{-1}\ord_E(u),\qquad
  \lambda_T=\min_{E\to T}d_E/a_E .
\]

\begin{lemma}\label{lem:prime-orders}
The section $R$ of $p^*L$ on $W$ extends rationally to $Z$. Put $M=\operatorname{div}(R)/a_0\sim_{\Q}p^*P$ and $\mu_T=\ord_T M$. For each minimizing $E$ one has
\begin{equation}\label{eq:boundary-coefficients}
  0\le 1-1/a_E\le\lambda_T-\mu_T<1 .
\end{equation}
\end{lemma}
\begin{proof}
In a coordinate box write $\tau=\prod_i t_i$ for the product of the local boundary equations. All poles of $u$ lie over $Z\setminus W$, so $(g^*\tau)^N u$ is regular for large $N$. Tensor with $(g^*\xi)^b$ for a volume frame $\xi$ on the box. By properness the $2/b$ density of this absolute form is integrable over smaller boxes. Applying Fubini and using \eqref{eq:powered-density} with the lower bound in \eqref{eq:frame-bounds}, we obtain
\[
  |\tau|^{2N/b}I\in L^1_{\rm loc},\qquad
  |\tau^{Na_0/b}F_s|^{2/a_0}
  =|\tau|^{2N/b}I\,\|p^*s_L\|^{-2/a_0}\in L^1_{\rm loc}.
\]
The submean inequality on polydisks of normal radii $|t_i|/2$ and fixed tangential radii bounds the last integrand by $C|\tau|^{-2}$ on a smaller box. Thus $\tau^{Na_0/b+a_0}F_s$ is bounded and extends holomorphically. By uniqueness the extensions define a meromorphic section of $p^*L$, rational by projectivity.

Near a general point of $T=(t=0)$, the coefficient $F_s$ is $t^{a_0\mu_T}$ times a unit. Each boundary parameter on $S$ pulls back to a power of $t$ times a unit, even if $p(T)$ lies in a crossing. Both bounds in \eqref{eq:frame-bounds} now imply
\begin{equation}\label{eq:integral-order}
  c|t|^{2\mu_T}\le I\le C|t|^{2\mu_T}(1+|\log|t||)^\gamma .
\end{equation}
Choose $N_T$ divisible by $b$ with $N_T\lambda_T$ integral and form
\[
  W_0=\frac{u^{N_T/b}(g^*\xi)^{N_T}}{(g^*t)^{N_T\lambda_T}},
  \qquad J_T=|t|^{-2\lambda_T}I .
\]
Here $g^*\xi$ denotes line bundle pullback. The absolute form $W_0$ has order $N_T(d_E-a_E\lambda_T)\ge0$ over $T$ and has no horizontal poles. Shrink the box to avoid the images of the remaining poles, which are closed by properness. On the analytic open subset obtained by intersecting the box with $W$, Fubini's theorem gives $g_*|W_0|^{2/N_T}=J_T|\xi|^2$. Since the omitted sets have measure zero, $J_T$ is locally integrable across $T$. By \eqref{eq:integral-order} the integral of $r^{2(\mu_T-\lambda_T)+1}$ at zero converges, whence $\lambda_T-\mu_T<1$.

At a general point of a minimizing $E$, $W_0$ is nonvanishing. Since $E\to T$ is generically submersive, we can absorb a unit into a local parameter and write $g(z,y,v)=(z^{a_E},y)$. On one inverse branch over a sector, integrate in a fixed smaller box of $v$. The inverse real Jacobian is $a_E^{-2}|t|^{-2(1-1/a_E)}$, so
\[
  c'|t|^{-2(1-1/a_E)}\le J_T\le C'|t|^{2(\mu_T-\lambda_T)}(1+|\log|t||)^\gamma .
\]
Comparison of powers proves \eqref{eq:boundary-coefficients}.
\end{proof}

\begin{proof}[Completion of the proof of Proposition~\ref{prop:ordinary-comparison}]
For $T$ meeting $W$ both $\lambda_T$ and $\mu_T$ vanish, since $g$ is smooth there with connected fibers, $u_z\not\equiv0$ and $R$ is a frame. Thus $\Lambda=\sum_T\lambda_T T$ is finite and $B=\Lambda-M$ has the required support and coefficients by Lemma~\ref{lem:prime-orders}. For fixed $p,L$, identify the $b$th powers as in Proposition~\ref{prop:unitary-realization} on the common Zariski-open subset. Replacing $s$ by $\lambda s$ multiplies $R$ by $\lambda^{a_0/b}$, shifting both orders by $\ord_T(\lambda)/b$ and leaving $B$ unchanged.

Take $m_0$ divisible by $a_0$ and all denominators. For $m_0\mid m$, identify $\cO_Z(mM)$ with $p^*L^{m/a_0}$ by sending the canonical rational section to $R^{m/a_0}$. Represent a section of $mD+h^*A$ by $\alpha'$ in $m(K_Z+B+p^*P)+h^*A$. With $s_{mB}$ the canonical section, the map in \eqref{eq:ordinary-sections} is
\begin{equation}\label{eq:form-comparison}
  \tau_Z=\frac{\alpha'}{s_{mB}R^{m/a_0}},\qquad
  \operatorname{div}(\tau_Z)+m\Lambda=\operatorname{div}(\alpha'),\qquad
  \alpha'\longmapsto u^{m/b}g^*\tau_Z .
\end{equation}
The rational form $\tau_Z$ takes values in $mK_Z+h^*A$. The pullback here is that of line bundles, since \eqref{eq:model-jacobians} already accounts for the Jacobians. On the generic fiber of $g$, the power $u^{m/b}$ spans, so every regular twisted form on $X$ determines a unique rational $\tau_Z$. Along the primes over $T$, regularity of the product is equivalent to
\[
  a_E\ord_T\tau_Z+md_E\ge0\ \text{for all }E\to T
  \quad\Longleftrightarrow\quad \ord_T\tau_Z+m\lambda_T\ge0 .
\]
For the converse, these tests cover the strict transforms of all vertical primes of $X_0$. At horizontal primes regularity holds on the generic fiber. Write $\tau_Z$ as the differential pullback of a rational form on $Z_0$. Its base Jacobian cancels the term $-m g^*K_{Z/Z_0}$ from $u^{m/b}$ in \eqref{eq:model-jacobians}. Thus the product is the differential pullback of the absolute twisted form on $X_0$. The latter is regular by the prime tests and normality, so $mK_{X/X_0}\ge0$ accounts for all new exceptional divisors. This argument applies over each Zariski-open subset of $Y$, and \eqref{eq:form-comparison} respects products and ratios.

Localize the resulting direct image isomorphism at the generic point of $Y$ and extend scalars to $\bar K$. The canonical factor from $Y$ is constant there. Take $m$ also divisible by a degree realizing $k$ on the geometric generic fiber of $f$. Products preserve its ratios, and $g$ is dominant on the geometric generic fibers over $Y$. Thus $mD$ has image dimension $k=\dim Z-\dim Y$ there, proving bigness.
\end{proof}

\section{Proof of Iitaka subadditivity}\label{sec:subadditivity}

Assume $k,\ell\ge0$ and keep the notation of Proposition~\ref{prop:ordinary-comparison}. We use $h$ and $p$ without assuming a factorization between them. For a related cancellation of twists, see \cite[\S7]{Ope}.

We recall \cite[Theorem~1.1]{LG} in the form needed here. Let $\Delta\ge0$ be a rational divisor with $(Z,\Delta)$ Kawamata log terminal (klt). Suppose that on every fiber $G$ of $h$ over a dense Zariski-open subset of $Y$ the pair $(G,\Delta|_G)$ is klt and $K_G+\Delta|_G$ is big. Then for some integer $N>0$ with $N\Delta$ integral, a linear subsystem of $|N(K_{Z/Y}+\Delta)|$ defines a rational map that is generically finite on a general fiber of $h$.

Fix an integer $j\ge1$. Choose a large rational $c>1$ and then a sufficiently small ample rational line bundle $A_S$ on $S$ so that $K_S+cP-A_S$ is big. Put
\[
  U=(c-1)P-A_S,\qquad V=K_S+P+U=K_S+cP-A_S.
\]
For $S$ a point take all these classes to be zero.

\begin{lemma}\label{lem:perturbed-system}
For an integer $s\ge j$, put
\[
  P_s=P-U/s,\qquad R_s=D-h^*K_Y-p^*U/s\sim_{\Q}K_{Z/Y}+B+p^*P_s .
\]
For each sufficiently large $s$ there are an integer $m>0$ clearing the equivalence and a subsystem $0\ne\Gamma_s\subset H^0(Z,mR_s)$ of image dimension $k$ on a general fiber of $h$.
\end{lemma}
\begin{proof}
For $s>c-1$ the class $P_s=(1-(c-1)/s)P+A_S/s$ is ample. On the geometric generic fiber of $h$, $R_s$ is big for $s\gg1$ by openness and Proposition~\ref{prop:ordinary-comparison}. For sufficiently divisible $v>1$ take a general $G_s\in|vP_s|$, zero on a point. The pulled-back system is basepoint-free on $Z$ and on all strata of $B$. By Bertini its general member is smooth, avoids strata with constant image and meets the others transversely. Thus $\Delta_s=B+p^*G_s/v$ has simple normal crossings and coefficients below one. Generic smoothness on the strata and removal of nondominant images ensure that the general fiber pair is also klt.

Subtract a fixed very ample line bundle from a sufficiently divisible multiple of $K_{Z/Y}+\Delta_s\sim_{\Q}R_s$. A nonzero section on the geometric generic fiber exists by bigness, so one exists over $\C(Y)$ by flat base change. Spread it out and shrink for base change and nonzero restrictions. Adding back the ample bundle proves bigness on every fiber over this Zariski-open subset of $Y$.

For $k>0$ and $\dim Y>0$, we apply \cite[Theorem~1.1]{LG} to $(Z,\Delta_s)$ over $Y$. For $Y$ a point, bigness suffices. If $k=0$, then $h$ is birational and we can use $(\det dh)^N s_{N\Delta_s}$ in a clearing degree $N$. In each case take the image under multiplication in a common multiple $m$ clearing the rational identifications. The ratios persist in this image.
\end{proof}

Fix $s,m,\Gamma_s$ as in Lemma~\ref{lem:perturbed-system}. Choose $r_Y>0$ with $|r_YK_Y|$ of image dimension $\ell$.

\begin{lemma}\label{lem:opposite-twists}
Both $D-p^*U/s$ and $D+p^*U$ have effective multiples.
\end{lemma}
\begin{proof}
Write $R_0=K_{Z/S}+B$. Choose $0\ne u_\Gamma\in\Gamma_s$. For every sufficiently divisible $\tau\ge2$ with $m\mid\tau$ and $r_Y\mid\tau$, choose $0\ne b_Y\in H^0(Y,\tau K_Y)$. Then
\begin{equation}\label{eq:base-product}
  \begin{aligned}
    0\ne u_{\rm ext}=u_\Gamma^{\tau/m}h^*b_Y
    &\in H^0(Z,\tau(D-p^*U/s))\\
    &\simeq H^0(Z,\tau R_0+p^*(\tau(K_S+P_s))).
  \end{aligned}
\end{equation}
The factor from $Y$ cancels the twist by $-h^*K_Y$ before restriction to a fiber of $p$, on which $h^*K_Y$ need not be trivial.

For the other twist, $D+p^*U\sim_{\Q}R_0+p^*V$. If $S$ is a point the two twists coincide. If $\dim Z=\dim S>0$, then $p$ is birational and we multiply $(\det dp)^\tau s_{\tau B}$ by the pullback of a nonzero section of $\tau V$ for sufficiently divisible $\tau$.

Suppose $0<\dim S<\dim Z$. For the single pole $\lambda$ following Lemma~\ref{lem:lift}, fix a positive line bundle $A_0$ on $S$ with $dd^c(\phi_{A_0}+\lambda)\ge\omega$ for a K\"ahler form $\omega$, uniformly in the center. Since $V$ is big, we can now take $\tau$ as in \eqref{eq:base-product} with $H^0(S,\tau V-K_S-A_0)\ne0$.

Over a small ball about a general $y_0\in S$, trivialize $\tau(K_S+P_s)$ and write $v_{\rm loc}$ for the resulting section of $\tau R_0$. By generic smoothness and base change we may assume $p$ smooth, $B$ relatively normal crossings, $p_*\cO_Z(\tau R_0)$ locally free with formation commuting with base change, and $v_y=v_{\rm loc}|_{Z_y}\ne0$ on each fiber $Z_y=p^{-1}(y)$ in the ball.

For $B=\sum b_i B_i$ equip $\cO_Z(\tau B)$ with the semipositive weight $\tau\varphi_B$, where $\varphi_B=\sum b_i\log|z_i|^2$ in adapted coordinates. The metric restricts to each of these fibers and the fiber section dimension equals the direct image rank. Since $b_i<1$, $|\zeta|^{2/\tau}e^{-\varphi_B}$ is locally integrable on the fiber for every holomorphic coefficient $\zeta$. In particular $v_y$ satisfies the nonvanishing condition of \cite[Theorem~4.2.7]{PT}. Thus the relative $\tau$-Bergman weight $\Phi$ on $\tau R_0$ extends to $Z$ with semipositive curvature.

By properness, finitely many relatively compact adapted charts cover the inverse image of a smaller closed ball. Boundedness of the coefficients and $b_i<1$ imply a uniform bound on the fiber integrals. Testing the Bergman supremum with $v_y/C_\tau^{\tau/2}$, we obtain
\[
  \int_{Z_y}|v_y|^{2/\tau}e^{-\varphi_B}\le C_\tau\quad\Longrightarrow\quad
  e^\Phi\ge C_\tau^{-\tau}|v_{\rm loc}|^2 .
\]
Consequently the semipositive weight $\psi=(1-1/\tau)\Phi+\varphi_B$ on $\tau R_0-K_{Z/S}$ satisfies almost everywhere
\begin{equation}\label{eq:bergman-lift}
  |v_{\rm loc}|^2e^{-\psi}\le C_\tau^{\tau-1}|v_{\rm loc}|^{2/\tau}e^{-\varphi_B}\in L^1_{\rm loc}.
\end{equation}
Tensor $v_{\rm loc}$ with the pullback of a local frame of $K_S+A_0$. This is a section of $K_Z+E$ for $E=\tau R_0-K_{Z/S}+p^*A_0$. By \eqref{eq:bergman-lift} we can apply Lemma~\ref{lem:lift} with weight $\psi+p^*\phi_{A_0}$ and a pole at $y_0$. The pole uses the fixed atlas, independently of the smaller ball supporting the section cutoff. The global section of $\tau R_0+p^*(K_S+A_0)$ agrees on $Z_{y_0}$ with the prescribed nonzero section. Multiply by the pullback of a nonzero section of $\tau V-K_S-A_0$.
\end{proof}

To cancel the perturbation in $jR_s$, we use the identities
\begin{equation}\label{eq:twist-balance}
  \begin{aligned}
    W_j&:=\frac{j+1}{s+1}(D+p^*U)+\frac{s-j}{s+1}(D-p^*U/s)=D+\frac js p^*U,\\
    jR_s+W_j&=(j+1)D-jh^*K_Y.
  \end{aligned}
\end{equation}
Since $s\ge j$, the coefficients in the first line are nonnegative and sum to one. Clearing denominators in Lemma~\ref{lem:opposite-twists} therefore produces an effective multiple of $W_j$. Take $t$ divisible by its degree and by $m,m_0,r_Y$, clearing all identifications. Fix $0\ne w\in H^0(Z,tW_j)$. By the birational identification in Section~\ref{sec:comparison} we may again write $X$ for the original source.

\begin{proposition}\label{prop:section-products}
For each integer $j\ge1$ there exist positive integers $m,t$ with $m\mid t$ such that for every integer $a\ge1$ and every $A\in\operatorname{Pic}(Y)$ there is an injection
\begin{equation}\label{eq:monomial-injection}
  \bigoplus_{\substack{\nu\in\Z_{\ge0}^k\\|\nu|\le d_a}} H^0(Y,A)
  \lhook\joinrel\longrightarrow H^0\bigl(X,N_aK_{X/Y}+f^*(atK_Y+A)\bigr),
\end{equation}
where $d_a=ajt/m$ and $N_a=a(j+1)t$. For $A=0$ the subsystem has image dimension $k$ on a general fiber.
\end{proposition}
\begin{proof}
By Lemma~\ref{lem:perturbed-system} choose $u_0,\ldots,u_k\in\Gamma_s$ so that $z_i=u_i/u_0$ for $1\le i\le k$ have independent vertical differentials at a general point of $Z$. At such a point with $h$ smooth and $wu_0\ne0$, the ratios and coordinates $y$ from $Y$ form local coordinates. For $b_\nu\in H^0(Y,A)$ indexed as in \eqref{eq:monomial-injection}, consider
\[
  v_\nu=u_0^{d_a-|\nu|}\prod_{i=1}^k u_i^{\nu_i},\qquad
  (b_\nu)_\nu\longmapsto w^a\sum_\nu v_\nu h^*b_\nu .
\]
Since $md_a=ajt$, \eqref{eq:twist-balance} makes $w^av_\nu$ a section of $N_aD-ajt h^*K_Y$. A relation divided by $w^au_0^{d_a}$ in a product box reads $\sum_\nu b_\nu(y)z^\nu=0$ in a local frame. For each $y$ in the box, this polynomial in $z$ vanishes on a nonempty analytic open subset of $\C^k$. Thus all coefficients vanish for every such $y$ and hence globally. Apply \eqref{eq:ordinary-sections} with twist $A-ajtK_Y$ and use $N_a-ajt=at$ to obtain \eqref{eq:monomial-injection}.

For $A=0$ the ratios include the pullbacks of all $z_i$, since $d_a\ge1$. Dominance of $g$ on general fibers over $Y$ and birational invariance preserve their rank. The image dimension is bounded above by $\kappa(F)=k$. For $k=0$ the single empty monomial restricts nontrivially.
\end{proof}

\begin{proof}[Proof of Theorem~\ref{thm:subadditivity}]
The inequality is automatic if $k$ or $\ell$ is $-\infty$. Otherwise take $A=ajtK_Y$ in Proposition~\ref{prop:section-products}. For all $a\ge1$ we have
\begin{equation}\label{eq:section-count}
  h^0(X,N_aK_X)\ge\binom{d_a+k}{k}h^0(Y,ajtK_Y)
  \ge\binom{d_a+k}{k}\binom{a+\ell}{\ell}.
\end{equation}
The first inequality counts the summands in \eqref{eq:monomial-injection}. For the second, $r_Y\mid jt$, so $|jtK_Y|$ has $\ell$ algebraically independent ratios with a common nonzero denominator. The monomials of degree at most $a$ in these ratios remain independent after multiplication by the $a$th power of the denominator. For $\ell=0$ only this power occurs.

For $a=1$, fixing a monomial in \eqref{eq:monomial-injection} recovers the base ratios and fixing the denominator recovers the fiber ratios. Together they have rank $\ell+k$.
\end{proof}

\begin{proof}[Proof of Corollary~\ref{cor:positive-twists}]
Choose $j\ge1$ with $(j+1)\delta>1$. Replacing $t$ by a multiple and $w$ by the corresponding power, make $q_\delta=t((j+1)\delta-1)$ a positive multiple of $r_Y$. With $A=aq_\delta K_Y$ the target in \eqref{eq:monomial-injection} is $H^0(X,N_aD_\delta)$ since $t+q_\delta=(j+1)t\delta$.

Use the $a$th power of a fixed nonzero section of $q_\delta K_Y$ with every monomial. Where its pullback and $wu_0$ are nonzero and the $z_i$ have independent vertical differentials, the ratios retain fiber rank $k$ for all $a$. Thus $N_\delta=(j+1)t$ suffices. Fixing one monomial recovers all base ratios in degrees $aq_\delta$. Passing to common multiples proves $f^*\mathcal K_Y(K_Y)\subseteq\mathcal K_X(D_\delta)$.

Whenever $D''\sim_{\Q}\alpha D'+E$ with $\alpha>0$ rational and $E\ge0$, we have $\mathcal K_X(D')\subseteq\mathcal K_X(D'')$. Indeed, for $x/y$ in degree $m$ take $N$ sufficiently divisible with $N\alpha=lm$. Multiply both entries of $xy^{l-1}/y^l$ by the canonical section of $NE$. For rational $0<u<v<w'$ the difference $D_{w'}-D_v$ has an effective multiple since $\ell\ge0$. Thus $\mathcal K_X(D_v)\subseteq\mathcal K_X(D_{w'})$. Conversely,
\[
  D_v=\frac{v-u}{w'-u}D_{w'}+\frac{w'-v}{w'-u}D_u .
\]
The preceding construction supplies an effective multiple of $D_u$, proving the reverse inclusion. Comparing with $D_1=K_X$ proves the equality for every positive rational parameter.
\end{proof}

\bibliographystyle{amsalpha}
\bibliography{references}

\end{document}